\documentclass[12pt]{amsart}
\usepackage{amsmath,amsthm,amsfonts,amssymb,times,latexsym,mathabx,url}

\newtheorem{theorem}{Theorem}[section]
\newtheorem{prop}[theorem]{Proposition}
\newtheorem{lem}[theorem]{Lemma}
\newtheorem{cor}[theorem]{Corollary}

\newtheorem{rem}[theorem]{Remark}
\numberwithin{equation}{section}

\renewcommand{\Im}{\operatorname{Im}}
\newcommand{\sgn}{\operatorname{sgn}}

\renewcommand{\a}{\alpha}
\renewcommand{\b}{\beta}

\renewcommand{\d}{\delta}
\newcommand{\e}{\varepsilon}
\renewcommand{\k}{\kappa}
\renewcommand{\l}{\lambda}

\newcommand{\B}{\mathcal{B}}
\newcommand{\E}{\mathbb{E}}
\newcommand{\D}{\Delta}

\newcommand{\N}{\mathbb{N}}
\renewcommand{\P}{\mathbb{P}}
\newcommand{\R}{{\mathbb R}}

\newcommand{\T}{{\mathbb T}}
\newcommand{\Z}{\mathbb{Z}}

\renewcommand{\phi}{\varphi}

\newcommand{\1}{\mathbf{1}}

\renewcommand{\Re}{\operatorname{Re}}
\newcommand{\Var}{\operatorname{Var}}

\renewcommand{\leq}{\leqslant}
\renewcommand{\geq}{\geqslant}

\begin{document}

\title{Further results on everywhere divergent Fourier series}

\author{Mikhail R. Gabdullin}

\address{Centre de Recerca Matemàtica\\
	Campus de Bellaterra, Edifici C
	08193 Bellaterra (Barcelona), Spain} 
\email{mikhail.gabdullin@gmail.com}

\begin{abstract}
Let a function $\varphi\colon[0,\infty)\to[0,\infty)$ and a sequence $\psi(m)$ be such that $\phi(u)/u$ is nondecreasing, $\psi(m)\geq1$ and $\phi(m)\psi(m)=o(m\sqrt{\log m})$ as $m\to\infty$. We show that there exists $f\in L(\T)$ such that
$$
\int_{\T}\phi(|f(x)|)dx <\infty 
$$	
and $\varlimsup_{m\to\infty}S_m(f,x)/\psi(m)=+\infty$ for every $x\in\T$, where $S_m(f,x)$ is the $m$-th partial sum of the Fourier series of $f$. This improves upon several previously known results.
\end{abstract}

\date{\today}	
\maketitle

\section{Introduction}

Let $\T=\R/2\pi\Z$ be the one-dimensional torus. Recall that for a function $f\in L(\T)$ its Fourier coefficients and partial sums of its Fourier series are defined by
$$
\widehat{f}(k)=\frac{1}{2\pi}\int_{\T}f(x)e^{-ikx}dx, \quad S_m(f,x)=\sum_{k=-m}^m\widehat{f}(k)e^{ikx}.
$$

One of the central questions in harmonic analysis is to determine the weakest integrability conditions under which the Fourier series of a function converges to the function almost everywhere. A major breakthrough was achieved by Carleson \cite{Car} in 1966, who proved that the Fourier series of every function in $f\in L^2(\T)$ converges almost everywhere to $f$. Hunt \cite{Hunt} subsequently extended this result to $L^p(\mathbb T)$ for every $p>1$. Since then, considerable effort has been devoted to understanding the endpoint of this range. In particular, Sjölin \cite{Sjolin} obtained convergence results for function classes closer to $L(\T)$, and Antonov \cite{An} in 1996 further improved these results by establishing almost-everywhere convergence for functions in $L\log L\log\log\log L(\T)$. A preprint by OpenAI \cite{AI}, posted only a few months ago, claims to establish almost-everywhere convergence of Fourier series for every function in $L\log L(\T)$.

In this paper, we focus on the negative side of this problem. In 1923, Kolmogorov \cite{Kol1} constructed an integrable function whose Fourier series diverges almost everywhere, and later he established \cite{Kol2} the existence of an everywhere divergent Fourier series of an integrable function. In 1981, K\"orner extended the latter result to the classes $\phi(L)$ with $\phi(u)=o(u\log\log u)$. In 2000, Konyagin further improved this result by extending it to the classes $\phi(L)$ with $\phi(u)=o(u\sqrt{\log u/\log\log u})$ and also showed that for any sequence $\psi(m)=o(\sqrt{\log m/\log\log m})$ there exists a function $f\in L(\T)$ with $\varlimsup_{m\to\infty}S_m(f,x)/\psi(m)=+\infty$ for every $x\in\T$, strengthening Chen's result \cite{Chen}.

Our main result is the following. 

\begin{theorem}\label{th1.1} 
Let a function $\varphi\colon[0,\infty)\to[0,\infty)$ and a sequence $\psi\colon\N\to\N$ be such that $\varphi(u)/u$ is nondecreasing, $\psi(m)\geq1$ and $\phi(m)\psi(m)=o(m\sqrt{\log m})$ as $m\to\infty$.  Then there exists $f\in L(\T)$ such that
$$
\int_{\T}\phi(|f(x)|)dx <\infty 
$$	
and $\varlimsup_{m\to\infty}S_m(f,x)/\psi(m)=+\infty$ for every $x\in\T$.
\end{theorem}

This immediately implies the following two corollaries. The first one follows by taking $\psi(m)=1$ and replacing $\phi(u)$ by $u\sup_{1\leq v\leq u}\phi(v)/v$ for $u\geq1$, while the second follows immediately by taking $\phi(u)=u$. 

\begin{cor}\label{cor1.2} 
Let a nondecreasing function $\varphi\colon[0,\infty)\to[0,\infty)$ be such that $\phi(u)=o(u\sqrt{\log u})$ as $u\to\infty$.  Then there exists $f\in L(\T)$ such that
$$
\int_{\T}\phi(|f(x)|)dx <\infty 
$$	
and $\varlimsup_{m\to\infty}S_m(f,x)=+\infty$ for every $x\in\T$.	
\end{cor}

\begin{cor}\label{cor1.3} 
Let a sequence $\psi\colon\N\to\N$ be such that $\psi(m)\geq1$ and $\psi(m)=o(\sqrt{\log m})$ as $m\to\infty$.  Then there exists $f\in L(\T)$ such that $\varlimsup_{m\to\infty}S_m(f,x)/\psi(m)=+\infty$ for every $x\in\T$.
\end{cor}


It is worth mentioning that the analogue of Corollary \ref{cor1.2} for the Fourier-Walsh system is due to Bochkarev \cite{Bochk}. Also, Corollary \ref{cor1.3} is consistent with Konyagin's conjecture that $S_m(f,x)=o(\sqrt{\log m})$ for every $f\in L(\T)$ and almost all $x\in\T$; see \cite[Conjecture 2.3]{KonCongress2006}. In this direction, Hardy's result \cite{Hardy}, which states that $S_m(f,x)=o(\log m)$ for every $f\in L(\T)$ and almost all $x\in\T$, has not been improved upon for over a century. We refer the interested reader to \cite{KonCongress2006} for further discussion and related topics.

\bigskip 

\textbf{Notation.} 
We write $X\ll Y$ or $X=O(Y)$ when $|X|\leq CY$ for some absolute constant $C>0$. 
Also, $\# A$ stands for the cardinality of a finite set $A$, and $|E|$ stands for the Lebesgue measure of a set $E$. The indicator function of an event $F$ is denoted by $\1_F$. By $C$ and $c$ we denote positive absolute constants which may vary from to line.

\medskip 

\textbf{Declaration of AI usage.} ChatGPT-6 Astra was used to assist with the development of this manuscript. All contributions were carefully checked by the author, who takes full responsibility for the content of the paper.


\section{Outline}

The classical way of constructing functions with everywhere divergent Fourier series is to find nonnegative trigonometric polynomials whose partial sums can be made pointwise large. This idea dates back to Kolmogoroff \cite{Kol1, Kol2}. As we will see below, the following statement easily implies Theorem \ref{th1.1}.

\begin{prop}\label{prop2.1}
There are absolute constants $C,c>0$ such that for every $n\geq1$ there is a nonnegative trigonometric polynomial $T_n$ of degree at most $e^{Cn^2}$ such that 
\begin{equation}\label{2.1}
\frac{1}{2\pi}\int_{\T}T_n(x)dx=1
\end{equation} 
and for every $x\in\T$ there exists $m=m(x,T_n)\geq 2^n$ with
\begin{equation}\label{2.2}
S_m(T_n,x) \geq cn.
\end{equation}		
\end{prop}

Importantly, the family of classes \(\phi(L)\) in Theorem \(\ref{th1.1}\) is determined by the relation between the degree of \(T_n\) and the lower bound for its partial sums in \(\eqref{2.2}\).
For instance, the corresponding result from \cite{Kon} has lower bound of order $n^{1/2}$ in (\ref{2.2}) for a polynomial of degree $n^{O(n)}$, and it implies the statement for $\phi$ and $\psi$ with $\phi(m)\psi(m)=o(m\sqrt{\log m/\log\log m})$. 

In turn, the standard way of constructing such polynomials is to use special discrete measures on $\T$. Let $N$ be large and take points 
\begin{equation}\label{2.3}
x_k=\frac{2\pi k}{N}+2\pi \eta_k, \quad k=0,\ldots,N-1,	
\end{equation}
on $\T$ with $\eta_k$ being somewhat small. Let $\d_x$ be the Dirac measure at the point $x$ and consider the probabilistic measure 
\begin{equation}\label{2.4}
\mu=N^{-1}\sum_{k=0}^{N-1}\d_{x_k}.	
\end{equation}
It is known that if the points $x_k$ enjoy the property that for most $l=0,\ldots,N-1$ there is $m_l$ such that the vector $(e^{im_lx_k})_k$ is, a sense, close to $(\sgn(k-l))_k$, then one can construct the desired polynomial $T_n$ from Proposition \ref{prop2.1}. This approach was developed by Stein \cite{Stein}, K\"orner \cite{Kor}, and Kahane \cite{Kah}. While the following statement is classical in nature, our quantitative refinement of it allows us to improve upon previous results from \cite{Kah,Kor,Kon}.

\begin{prop}\label{prop2.2}
Let $n$ be large and $N=2^n$. There are absolute constants $C,c>0$ and numbers $\{\eta_k\} _{k=0}^{N-1}$ such that
\begin{equation}\label{2.5}
\max_k|\eta_k|\ll N^{-2}	
\end{equation}
and for the points (\ref{2.3}) and for all but $O(Nn^{-1})$ numbers $l=0,\ldots,N-1$ there is a positive integer $m_l\leq \exp(Cn^2)$ with
\begin{equation}\label{2.6}
\bigg|\sum_{\substack{k=0 \\ k\neq l}}^{N-1}\frac{e^{im_lx_k}}{k-l}\bigg| \geq cn.	
\end{equation}
\end{prop}

One can think of this as a kind of discretization principle: instead of working with all the points $x\in\T$, it is enough to take care only of the points $x_k$ which are very close to the uniform grid. We also note that in \cite{Kon}, the sum on the left-hand side of (2.6) is referred to as the discrete Hilbert transform. 

Now we discuss different approaches to proving previous analogues of Proposition \ref{prop2.2}. A natural first instinct is to make the sums (\ref{2.6}) large by ``brute force'', that is, to define
\begin{equation}\label{Kor80s} 
x_k=\frac{2\pi k}{N}+2\pi N^{-2}100^{-k}, \quad k=0,\ldots,N-1.	
\end{equation}
Then for every $l$ one can take the number
$$
m_l=N^2\sum_{k=0}^{N-1}\left(0.5-\frac{\sgn(k-l)}{4}\right)100^k, 
$$ 
which is at most $N^2100^N$. We have
$$
\Im e^{im_lx_k}=\sin\Big(2\pi (0.5-0.25\sgn (k-l)+\theta_k)\Big)=\sgn(k-l)\cos 2\pi\theta_k, 
$$
where $|\theta_k| \leq 0.75\sum_{j=1}^{\infty}100^{-j}\leq 0.01$. Thus, for every $k\neq l$,
$$
\Im \frac{e^{im_lx_k}}{k-l} \geq \frac{0.9}{|k-l|}, 
$$
and (\ref{2.6}) follows. This is essentially the argument from \cite{Kor}. However, this ``lacunary'' choice of $x_k$ and $m_l$ is too expensive, since the upper bound for $m_l$ is double exponential in $n$ (though $N$ need not be a power of $2$ here) and thus it implies only the result with $\phi(u)=o(u\log\log u)$.  

Another quite instructive way to achieve some degree of independence among the differences $x_k-2\pi k/N$, namely, by choosing them at random, was introduced in  \cite{Kah}; however, it does not seem to allow to beat the threshold $u\log\log u$. To illustrate the idea, we provide a different, but short and transparent probabilistic argument which yields the same result. Let $N$ be a large positive integer and $n$ be a parameter. Let $u=(u_0,\ldots,u_{N-1})$ be a vector of independent random variables uniformly distributed on $[-1/2,1/2]$, and set
$$
x_k=x_k(u)=\frac{2\pi k}{N}+2\pi N^{-2}u_k, \quad k=0,\ldots,N-1.
$$
For $0\leq l<N-n$, define the interval
$$
I_l=\{l+1,\ldots, l+n\}.
$$
Fix $l$ as above. By Dirichlet's approximation theorem, 
 there is an integer $1\leq q_l\leq 6^n$ with
\begin{equation}\label{q-def}
\min_{v\in\Z}|q_lu_k-v| \leq 1/6 \quad \mbox{ for all $k\in I_l$};
\end{equation}
note that $q_l$ depends only on $l$ and the $u_k$ with $k\in I_l$, and not on the $u_k$ with $k\notin I_l$. Now we call a number $l$ \textit{bad} if
$$
\sum_{\substack{k=0\\ k\notin I_l, k\neq l}}^{N-1} \frac{\cos 2\pi q_lu_k}{k-l}  \geq 0.1\log n,
$$
and call it \textit{good} otherwise. For $k\neq l, k\notin I_l$, the random variables $(\cos 2\pi q_lu_k)/(k-l)$ are independent, have zero mean and variance $\ll (k-l)^{-2}$, and bounded in magnitude by $1/|k-l|$. Hoeffding's inequality \cite{Hoeffding} implies
$$
\P(l \mbox{ is bad } | u_k, k\in I_l) \ll e^{-c(\log n)^2},
$$
and this bound holds uniformly in the values of $(u_k)_{k\in I_l}$.
Averaging over these variables gives
$$
\P(l \mbox{ is bad } ) \ll e^{-c(\log n)^2}.
$$ 
Therefore, by Markov's inequality, all but $O(Ne^{-c(\log n)^2})$ numbers $0\leq l<N-n$ are good with probability at least $1/2$. Fix a vector $u$ with this property (so that all $x_k$ and $q_l$ become deterministic) and define $m_l=N^2q_l$ for every good $l$. Then by (\ref{q-def}), for these $l$ we have
$$
\Re \sum_{k\neq l}\frac{e^{im_lx_k}}{k-l} \geq 0.4\log n+O(1).  
$$
Also, $m_l\leq N^26^n$ for all good $l$. Choosing $n=\lfloor \log N\rfloor$ (say), we get a version of Proposition \ref{prop2.2} with the $\log\log$-dependence between the parameters.

A much more efficient idea was used in \cite{Kon}. For $N=2^n$ and a number $0\leq k<N$, let
$$
k=\sum_{j=1}^n\k_j2^{n-j} 
$$
be its binary expansion, so that $\k_j\in\{0,1\}$ for each $j=1,\ldots,n$. Define the points (here our choice differs a bit from that of \cite{Kon}, but this is in fact not important)
\begin{equation}\label{pointsKon} 
x_k=\frac{2\pi k}{N}+2\pi N^{-2}\sum_{j=1}^n(2\k_j-1)n^{-2j}, \quad k=0,\ldots,N-1,	
\end{equation}
and note that (\ref{2.5}) holds. Assume that for every $0\leq l<N$ one can find numbers $\gamma_1,\ldots,\gamma_n\in[0,1)$ with
\begin{equation}\label{Kon2000} 
\bigg|\sum_{\substack{k=0\\k\neq l}}^{N-1}\frac{e^{2\pi i\sum_{j=1}^n(2\k_j-1)\gamma_j}}{k-l}\bigg| \geq cn^{1/2}.	
\end{equation}
Then one can take 
\begin{equation}\label{m_lKon}
m_l=N^2\sum_{j=1}^n\lfloor n^2\gamma_j\rfloor n^{2j-2}	
\end{equation}
and note that 
\begin{align*} 
m_lx_k & \equiv 2\pi\sum_{j=1}^n(2\k_j-1)\big(\gamma_j+O(n^{-2})\big) +O\Big(\sum_{j>j'}n^{2(j'-j)}\Big)  \pmod{2\pi} \\
&\equiv 2\pi\sum_{j=1}^n(2\k_j-1)\gamma_j+O(n^{-1}) \pmod{2\pi}. 
\end{align*}
From here and (\ref{Kon2000}) we immediately conclude that 
$$
\bigg|\sum_{\substack{k=0\\ k\neq l}}^{N-1}\frac{e^{im_lx_k}}{k-l}\bigg| \gg n^{1/2},
$$
and also $m_l \leq n^{O(n)}$ for all $l$; as we discussed above, this implies the (weaker) analog of Theorem \ref{th1.1}. We see that the choice (\ref{Kon2000}) of the points $x_k$ retains a certain degree of independence of the quantities $x_k-2\pi k/N$, as in (\ref{Kor80s}), but achieves this at a lower cost. The main challenge in this approach is to establish (\ref{Kon2000}), and this is the most complicated part of the paper \cite{Kon}. 

Our proof also makes use of the binary expansions of numbers $k=\sum_{j=1}^n\k_j2^{n-j}$ and $l=\sum_{j=1}^n\l_j2^{n-j}$. Let $r\in\N$ be a parameter and define the vectors
$$
s_j(k)=(\k_{j-r},\ldots,\k_{j-1}), \quad s_j(l)=(\l_{j-r},\ldots,\l_{j-1})
$$
(with leading zeros added if $j\leq r$). Put
$$
A_l(k)=\sum_{j=1}^n(\k_j-\l_j)\1_{\{s_j(k)=s_j(l)\}}.
$$
For $k\neq l$, the first digit at which $k$ and $l$ differ contributes exactly $\sgn(k-l)$ to $A_l(k)$. A later digit can contribute only if the preceding $r$ digits agree again. For each such position $j>r$, the corresponding values of $k$ lie in intervals of length $2^{n-j}$ at distance at least $2^{n-j+r}$ from $l$. This limits the contribution of the later digits to the weighted sum and yields 
$$
\sum_{k\neq l}\frac{\sin(A_l(k)\pi/2)}{k-l} \gg n,	
$$
provided that $q=2^r\geq An$ for $A>0$ large enough. In order to approximate the above numerator by $\Im e^{im_lx_k}$, we define some numbers $t_j(k)$ and $a_j(l)$ which encode the vectors $s_j(k)$ and $s_j(l)$, respectively, and lie in the interval $[2q(j-1),2qj)$. We then make the main choice of $x_k$ and $m_l$ as follows. Let $B$ be sufficiently large positive integer divisible by $4$ and set
\begin{equation*}
x_k=\frac{2\pi k}{N}+2\pi N^{-2}B^{-1}\sum_{j=1}^nB^{-t_j(k)}, \quad 0\leq k<N.	
\end{equation*}
and 
\begin{equation*}
m_l=N^2\Big(B^{2qn+1}+0.25B\sum_{j=1}^n(1-2\l_j)B^{a_j(l)}\Big), \quad 0\leq l<N.
\end{equation*}
This choice is in the spirit of (\ref{pointsKon}) and (\ref{m_lKon}) from \cite{Kon}, and, as we will see, it allows $m_lx_k$ to be close to $A_l(k)\pi/2$ modulo $2\pi$. We give the full construction and proof in Section \ref{sec4}.

\smallskip 

It is worth mentioning that the above approaches from \cite{Kor} and \cite{Kon} give versions of Proposition \ref{prop2.2} with no exceptional set of values $l$. Although it might be possible to modify our proof to make it work for every $l$ as well, we believe that allowing for an exceptional set of $o(N)$ values of $l$ provides considerably more flexibility. We have therefore opted for the present exposition.

\smallskip 

We conclude this section by deriving Theorem \ref{th1.1} from
Proposition \ref{prop2.1}. Proposition \ref{prop2.1} will be deduced from
Proposition \ref{prop2.2} in Section \ref{sec3}. These arguments are standard and well-known to the specialists; our exposition closely follows that of \cite{Kon}. Finally, we prove Proposition \ref{prop2.2} in Section \ref{sec4}.

\begin{proof}[Proof of Theorem \ref{th1.1}]
Fix $\phi$ and $\psi$ as in the theorem and let $\rho(u)=\phi(u)/u$ for short. We will construct the desired function $f$ in the form
\begin{equation*}
f(x)=\sum_{j=1}^{\infty}a_jT_{n_j}(x), 	
\end{equation*}
where $T_{n_j}$ are polynomials from Proposition \ref{prop2.1} and the sequences $a_k$ and $n_k$ are chosen inductively as follows. Let $C$ and $c$ be the constants from Proposition \ref{prop2.1}. Set $D_n=\lceil e^{Cn^2}\rceil$ and $L_n=2D_n+1$. Note that $\psi(L_n)\rho(L_n)=o(n)$ by the assumptions on $\phi$. Therefore, we can find an increasing sequence $\{n_j\}_{j=1}^{\infty}$ with $n_1$ large enough,
\begin{equation}\label{2.7}
2^{n_j}\geq D_{n_{j-1}}
\end{equation}	
and
\begin{equation}\label{2.8}
\frac{\psi(L_{n_j})j}{n_j} \leq \frac{4^{-j}}{L_{n_{j-1}}\rho(L_{n_j})}=:a_j	
\end{equation} 
for each $j$ (we set $D_{n_0}=1$). In particular, $2^ja_j\leq 1$. Using $0\leq T_{n_j}(x)\leq L_{n_j}$ for all $x\in \T$ and (\ref{2.1}), we obtain
$$
\frac{1}{2\pi}\int_{\T}\phi(2^ja_jT_{n_j}(x))dx \leq 2^ja_j\rho(L_{n_j})\frac{1}{2\pi}\int_{\T}T_{n_j}(x)dx\leq 2^{-j}, 
$$
where we used that $\rho$ is nondecreasing. Now the simple inequality $\sum_{j\geq1}u_j\leq \sup_{j\geq1}2^ju_j$ (valid for any nonnegative numbers $u_j$) gives $\phi(\sum_{j}u_j)\leq \sum_{j}\phi(2^ju_j)$ and hence
$$
\int_{\T}\phi(f(x))dx \leq \sum_{j=1}^{\infty} 2^{-j}=1.
$$
Besides, for every $x\in\T$ and $j\geq1$ there is $m_j=m(x,T_{n_j})\in  [2^{n_j},D_{n_j}]$ with (\ref{2.2}). Using (\ref{2.7}) and recalling again that $T_{n_j}$ are nonnegative, we see that
$$
S_{m_j}(f,x) =\sum_{i<j}a_iT_{n_i}(x)+a_jS_{m_j}(T_{n_j},x)+\sum_{i>j}a_iS_{m_j}(T_{n_i},x) \geq ca_jn_j+\sum_{i>j}a_iS_{m_j}(T_{n_i},x).
$$
Finally, $\widehat{T_{n_j}}(l)\leq (2\pi)^{-1}\int_{\T}|T_{n_j}(x)|dx= (2\pi)^{-1}\int_{\T}T_{n_j}(x)dx=1$ by (\ref{2.1}), and hence $|S_{m_j}(T_{n_i},x)|\leq 2m_j+1 \leq L_{n_j}$ for each $i>j$. By (\ref{2.8}),
\begin{equation}\label{2.9}
S_{m_j}(f,x)\geq ca_jn_j\psi(D_{n_j})-\sum_{i>j}4^{-i} \geq cj\psi(m_j)-O(1), 	
\end{equation}
so that $\varlimsup_{m\to\infty}S_m(f,x)/\psi(m)=+\infty$ by (\ref{2.8}) (here we used that $\psi$ is nondecreasing and $m_j\leq D_{n_j}$). This concludes the proof. 
\end{proof}

\section{Proof of Proposition \ref{prop2.1} assuming Proposition \ref{prop2.2}}  \label{sec3}

The proof consists of three parts. In the first part, we use Proposition \ref{prop2.2} to estimate the partial sums of the Fourier series of the measure $\mu$ defined in (\ref{2.4}). Next, using Fej\'er kernels, we construct a nonnegative trigonometric polynomial $T$ satisfying the condition of Proposition \ref{prop2.1} on a set of measure $2\pi-o(1)$ as $n\to\infty$. Finally, we take care of the remaining points by constructing another nonnegative trigonometric polynomial $Q$ satisfying the required condition at these points.

\subsection{Estimating the partial sums of $\mu$}

Recall that the partial sums of Fourier series of $\mu$ are defined by 
$$
S_m(\mu,x)=\sum_{|k|\leq m}\widehat{\mu}(k)e^{ikx}, \quad \widehat{\mu}(k)=\int_{\T}e^{-ikx}d\mu(x).
$$
Let 
\begin{equation}\label{3.1} 
\D=D/(Nn)
\end{equation}
with $D>0$ being a large enough constant to be chosen later. Let also 
$$
\D_0=\max_k|x_k-2\pi k/N|,
$$
so that $\D_0\ll N^{-2}$ by (\ref{2.5}). For $0\leq k,l<N$, define $(k-l)_n$ to be the residue of $k-l$ modulo $N$ having the smallest absolute value, that is, 
$$
(k-l)_n=\begin{cases}
	k-l, & |k-l|\leq N/2, \\
	k-l+N, & k-l<-N/2, \\
	k-l-N, & k-l>N/2.	
\end{cases}
$$
Lemma 3.3 of \cite{Kon} then states that
\begin{equation}\label{3.2} 
\left|S_m(\mu,x)-\frac{1}{\pi}\Im\left(e^{-imx}\sum_{k\neq l}\frac{e^{imx_k}}{(k-l)_n}\right)\right| \ll 1+\frac{1}{N(\D-\D_0)} \ll n/D
\end{equation}
for every $m\in\N$, every $l=0,\ldots,N-1$ and every point $x\in E_l$, where 
$$
E_l:=[2\pi l/N+\D,2\pi (l+1)/N-\D].
$$ 
First, we need to replace $(k-l)_n$ in (\ref{3.2}) by $k-l$, so that one can apply the estimate (\ref{2.6}). Let $\e>0$ be a small enough constant and fix $l$ with 
\begin{equation}\label{3.3}
N^{1-\e}\leq l\leq N-N^{1-\e}.
\end{equation}
If $N^{1-\e} \leq l\leq N/2$, then 
\begin{align*} 
\left|\sum_{k\neq l}\frac{1}{k-l}-\sum_{k\neq l}\frac{1}{(k-l)_n}\right|=\left|\sum_{k-l>N/2}\left(\frac{1}{k-l}-\frac{1}{k-l-N}\right)\right|&=\\
\sum_{r=N/2}^{N-l}\left(\frac1r+\frac{1}{N-r}\right)&\leq (\e\log 2)n+O(1),
\end{align*}
and, if $N/2\leq l\leq N-N^{1-\e}$, similarly
\begin{align*} 
\left|\sum_{k\neq l}\frac{1}{k-l}-\sum_{k\neq l}\frac{1}{(k-l)_n}\right|=\left|\sum_{k-l<-N/2}\left(\frac{1}{k-l}-\frac{1}{k-l+N}\right)\right|&=\\
\sum_{r=l}^{N/2}\left(\frac1r+\frac{1}{N-r}\right)&\leq (\e\log 2)n+O(1).
\end{align*} 
The same estimate holds with any numerators of magnitude $1$. Hence, (\ref{3.2}) give 
\begin{equation}\label{3.4} 
\left|S_m(\mu,x)-\frac{1}{\pi}\Im\left(e^{-imx}\sum_{k\neq l}\frac{e^{imx_k}}{k-l}\right)\right| \ll (D^{-1}+\e)n
\end{equation}
for every $m$, every $l$ with (\ref{3.3}) and every $x\in E_l$. Let $\B$ be the set of exceptional $l$ in Proposition \ref{prop2.2}. Define 
\begin{equation}\label{3.5}
E_{good}=\bigcup_{\substack{N^{1-\e}\leq l\leq N-N^{1-\e}\\ l\notin \B}}\left[\frac{2\pi l}{N}+\D,\frac{2\pi l+\pi}{N}-\D\right]\cup \left[\frac{2\pi l+\pi}{N}+\D, \frac{2\pi (l+1)}{N}-\D\right];
\end{equation}
note that for some technical reasons (more precisely, because of Lemma \ref{lem3.1} below), we need to remove a small interval in the middle of $E_l$. Fix $x\in E_{good}$; then $x\in E_l$ for some ``good'' $l$. Proposition \ref{prop2.2} guarantees the existence of $m_l$ with (\ref{2.6}). We will choose $m_x=m_l+Ns$ for some positive integer $s$. Let $v=v(x,N)\in[0,1)$ be defined by
$$
e^{-im_lx}\sum_{k\neq l}\frac{e^{im_lx_k}}{k-l}=e^{2\pi iv}\left|\sum_{k\neq l}\frac{e^{im_lx_k}}{k-l}\right|.
$$ 
Denoting $u=-Nx/(2\pi)$, we see that (\ref{3.4}) implies
\begin{align}\label{3.6}
S_{m_x}(\mu,x) & \geq \frac{1}{\pi}\Im\left(e^{-i(m_l+Ns)x}\sum_{k\neq l}\frac{e^{im_lx_k}}{k-l}e^{isNx_k}\right)-O((D^{-1}+\e)n) \\ \nonumber & 
\geq \frac{1}{\pi}\Im\left(e^{2\pi i(v+su)}\left|\sum_{k\neq l}\frac{e^{im_lx_k}}{k-l}\right|(1+O(sN\D_0))\right)-O((D^{-1}+\e)n) \\ \nonumber &
\geq  \frac{1}{\pi}\Im\left(e^{2\pi i(v+su)}\left|\sum_{k\neq l}\frac{e^{im_lx_k}}{k-l}\right|\right)-O\Big((D^{-1}+\e)n+snN^{-1}\Big) 
\end{align}
by the definition of $\D_0$ together with (\ref{2.5}). 

Now we need the following observation, which is Lemma 3.1 from \cite{Kon}. We provide a short self-contained proof. 

\begin{lem}\label{lem3.1}
Assume that $0<\a<1/4$. Let $v\in \R$ and $u\in\R$ be such that $\a\leq \|u\|\leq 1/2-\a$. Then there is a positive integer $s\leq 2/\a+2$ with 
\begin{equation}\label{3.7} 
v+su \in [1/12,5/12] \pmod1.	
\end{equation}
\end{lem}

\begin{proof}
We consider two cases. If $\a\leq \|u\|\leq 1/3$, then there is a desired $s$ in the interval $[1,\lfloor1/\a\rfloor+1]$, because the corresponding numbers $v+su$ form $1/3$-net in $\T$. If $1/3<\|u\|\leq 1/2-\a$ (which is possible only if $\a<1/6$), then $\|2u\|=1-2\|u\|\in(2\a,1/3)$ and similarly there is an integer $s\in[1,\lfloor1/\a\rfloor+1]$ with $v+2su \in [1/12,5/12]\pmod1$. Therefore, one can always find the desired positive integer $s\leq 2/\a+2$. 	
\end{proof}

Note that the conclusion of the lemma may fail if $\|u\|=1/2$. 
However, for $x\in E_{good}$ we have $\D N/(2\pi)\leq\|u\|\leq 1/2-\D N/(2\pi)$, and thus there is an integer $1\leq s\ll n/D$ with (\ref{3.7}) by the lemma. Then (\ref{3.6}) and (\ref{2.6}) give
\begin{equation}\label{3.8}
S_{m_x}(\mu,x)\geq \frac{c}{2\pi}n-O\big((D^{-1}+\e)n\big)\geq 0.1cn,	
\end{equation}
provided that $D^{-1}$ and $\e$ are small enough depending on $c$. Note that the chosen value of $m_x=Ns+m_l$ satisfies $N\leq m_x\leq 2M$, where 
\begin{equation}\label{3.9}
M=\lceil \exp(Cn^2)\rceil 
\end{equation}
is the upper bound for the numbers $m_l$ from Proposition \ref{prop2.1}.  

\subsection{Covering most points on $\T$} Now we are ready to construct the polynomial $T_1$. Let 
$$
F_m(x)=\sum_{j=-m}^m\left(1-\frac{|j|}{m+1}\right)e^{ijx}=\frac{1}{m+1}\left|\sum_{j=0}^me^{ijx}\right|^2 
$$ be the Fej\'er kernel of order $m$. It is nonnegative and satisfies 
\begin{align*}
F_m(0) =m+1, \quad 
\frac{1}{2\pi}\int_{\T}F_m(x)dx=1.
\end{align*} 
Also,
$$
\max_{x\in\T}|F_m'(x)| \leq \sum_{j=-m}^m\left(1-\frac{|j|}{m+1}\right)|j| \leq m(F_m(0)-1)=m^2,	
$$
and, in particular,
\begin{equation}\label{3.10}
|F_m(x)|\geq m+1-m^2|x|.
\end{equation}
We define
\begin{equation*}
T(x)=N^{-1}\sum_{k=0}^{N-1}F_{M^2}(x-x_k).	
\end{equation*}
Note that one can write 
$$
S_m(\d_{x_k},x)=\sum_{|j|\leq m}e^{ij(x-x_k)}.
$$
Therefore, if $m\leq M$, then
$$
|S_m(F_{M^2},x-x_k)-S_m(\d_{x_k},x)| \leq \sum_{|j|\leq m}\frac{|j|}{M^2+1} \leq 2
$$
and by linearity also (recall the definition (\ref{2.4}) of $\mu$)
$$
|S_m(T,x)-S_m(\mu,x)| \leq 2.
$$
Hence, it follows from (\ref{3.8}) that for any $x\in E_{good}$ there is $N\leq m_x\leq 2M$ with 
\begin{equation}\label{3.11}
S_{m_x}(T,x)\geq 0.1cn-2.	
\end{equation}

\begin{rem}
Note that 
$$
|E_{good}|=2\pi-O((N^{1-\e}+|\B|)N^{-1}+\D N)=2\pi-O(n^{-1}).
$$ 
Thus, the polynomial $T$ alone suffices to establish the almost-everywhere analogue of Theorem \ref{th1.1}. Indeed, one can just follow the argument from the previous section and additionally make sure that ${n_j}$ is chosen such that $\sum_j1/n_j<\infty$. Then the Borel-Cantelli lemma guarantees that (\ref{2.9}) holds for almost all $x\in\T$ and all large enough (depending on $x$) indices $j$.	Also, to make it work one need not even have a specific estimate on $\#\B$, simply $\#\B=o(N)$ as $N\to\infty$ suffices.
\end{rem}

\subsection{Filling the gaps}

To handle the remaining points, we set
$$
Q(x)=F_{\lfloor n/(10D) \rfloor}(2Nx)+nN^{-1}\sum_{l\in\B}F_{\lfloor N/10\rfloor}\left(x-\frac{(2l+1)\pi}{N}\right)
$$
and
$$
T_n(x)=T(x)+Q(x).
$$
Clearly $\deg Q\leq 0.1N$ and also $Q(x)\geq0$, so that $T_n(x)\geq0$ as well. For $x\in \T\setminus E_{good}$, we take $m_x=M^2$ so that 
$$ 
S_{m_x}(T_n,x)=T_n(x)\geq Q(x).
$$
Note that $x\in \T\setminus E_{good}$ implies either $x\in [2\pi l/N+\D, (2\pi l+\pi)/N-\D]$ for some $0\leq l<N$ or $x\in [2\pi l_0/N-\D, 2\pi (l_0+1)/N+\D]$ for some $l_0\in\B$. In the former case, $\|Nx/\pi\|\leq N\D/\pi=D/(\pi n)$ and (\ref{3.10}) gives
$$
F_{\lfloor n/(10D)\rfloor }(2Nx)=F_{\lfloor n/(10D)\rfloor }(2\pi\|Nx/\pi\|) \geq 0.1nD^{-1}-0.01n^2D^{-2}(2D/n) \geq 0.05D^{-1}n, 
$$
whereas in the latter case $|x-2\pi (l_0+1)/N|\leq N^{-1}$ and similarly
$$
F_{\lfloor N/10\rfloor}\left(x-\frac{(2l_0+1)\pi}{N}\right) \geq 0.1N-0.01N =0.09N,
$$
so that 
$$
nN^{-1}\sum_{l\in \B}F_{\lfloor N/10\rfloor}\left(x-\frac{(2l+1)\pi}{N}\right) \geq 0.09n.
$$
Finally, since $\deg Q<N\leq m_l$, the polynomial $Q$ does not affect the argument from the previous subsection: for $x\in E_{good}$ we chose $m_x\geq N$ and thus
$$
S_{m_x}(T_n,x)=S_{m_x}(T_n,x)+Q(x) \geq S_{m_x}(T,x) \geq cn.
$$
Also $\#\B\ll Nn^{-1}$ and therefore
$$
\frac{1}{2\pi}\int_{\T}T_n(x)dx \ll 1,
$$
and normalizing $T_n$ concludes the proof of Proposition \ref{prop2.1}.

\smallskip 

It remains to establish Proposition \ref{prop2.2}. This will be achieved
in the next section.

\section{Proof of Proposition \ref{prop2.2}} \label{sec4}

As before, let $n$ be large and $N=2^n$. For numbers $k,l\in\{0,1,\ldots,N-1\}$, write their binary expansions
\begin{equation}\label{4.1}
k=\sum_{j=1}^n\k_j2^{n-j}, \quad l=\sum_{j=1}^n\l_j2^{n-j},	
\end{equation}
so that $\k_j,\l_j\in \{0,1\}$ for each $j=1,\ldots,n$. We also set $\k_{\nu}=\l_{\nu}=0$ for $\nu\leq0$. For now we think of $l$ as being fixed and of $k$ as a variable. Let $r\ll \log n$ be an integer parameter to be chosen later and $q=2^r$. We introduce the function 
\begin{equation}\label{4.2}
s_j(k)=(\k_{j-r},\ldots,\k_{j-1}).	
\end{equation}

Before defining the points $x_k$, we illustrate our main idea. It turns out that, for a fixed $l$, the numbers
$$
A_l(k):=\sum_{j=1}^n(\k_j-\l_j)\1_{s_j(k)=s_j(l)}
$$
allow the following estimate.

\begin{lem}\label{lem4.1}
Let $0\leq l<N$ be fixed. Then
\begin{equation}\label{4.3}
\sum_{k\neq l}\frac{\sin(A_l(k)\pi/2)}{k-l} \geq n\log2 - O(n^2q^{-1}).	
\end{equation}
\end{lem}

\begin{proof}
Let $g(k)=\min\{1\leq j\leq n: \k_j\neq \l_j\}$, so that $\sgn(k-l)=\k_{g(k)}-\l_{g(k)}$ and $\k_j=\l_j$ for $j=1,\ldots,g(k)-1$. Thus,
$$
A_l(k)=\sgn(k-l)+\sum_{j>g(k)}(\k_j-\l_j)\1_{s_j(k)=s_j(l)}. 
$$
Let
$$
R_l(k)=\#\{j>g(k): s_j(k)=s_j(l), \k_j\neq \l_j\}
$$
be the number of nonzero terms in the previous sum. Since $|\sin a-\sin b|\leq |a-b|$, the left side of (\ref{4.3}) is
\begin{align}\label{4.4}
\sum_{k\neq l}\frac{\sin (A_l(k)\pi/2)}{k-l}=\sum_{k\neq l}\frac{1}{|k-l|}+R,		
\end{align}	
where
\begin{equation}\label{4.5}
|R|\ll \sum_{k\neq l}\frac{R_l(k)}{|k-l|}= \sum_{j=2}^n\sum_{\substack{k\neq l: \\ g(k)<j}}\frac{\1(\k_j=1-\l_j, s_j(k)=s_j(l))}{|k-l|}. 
\end{equation}
Note that if $j\leq r$, then the conditions 
\begin{equation}\label{condL4.1}
\k_j=1-\l_j, \quad s_j(k)=s_j(l)	
\end{equation} 
imply that $g(k)=j$, which we rule out. We may therefore assume that $j>r$. Put $L=2^{n-j}$. The conditions (\ref{condL4.1}) define the digits $\k_{j-r},\ldots, \k_{j-1}, \k_{j}$ of $k$. It means that $k$ belongs to an interval of the form 
$$
I_{u,j}=\{2qLu+b_j,\ldots,2qLu+b_j+L-1\},
$$
where $0\leq u\leq 2^{j-r-1}-1$ and
$$
b_j=\l_{j-r}2^{n-j+r}+\ldots+\l_{j-1}2^{n-j+1}+(1-\l_j)2^{n-j}.
$$ 
Let 
$$
u_0=\l_12^{j-r-2}+\l_22^{j-r-3}+\ldots+\l_{j-r-1},
$$ 
so that the number $2Lqu_0$ is the ``prefix'' of $l$, and note that we necessarily have $u\neq u_0$ since the numbers $k\in I_{u_0,j}$ have $g(k)=j$. Now for $u\neq u_0$ and $k\in I_{u,j}$ we have
$$
|k-l| \geq 2Lq|u-u_0|-2L \geq |u-u_0|Lq
$$
and
$$
\sum_{k\in I_{u,j}}\frac{1}{|k-l|} \ll \frac{|I_{u,j}|}{|u-u_0|Lq} \ll \frac{1}{|u-u_0|q}
$$
Summing over $u$, we see that the contribution of every $j>r$ to the right side of (\ref{4.5}) is $\ll (j-r)q^{-1}$. Thus, summing over $j>r$, we obtain 
$$
R \ll n^2q^{-1}.
$$ 
The claim now follows from (\ref{4.4}) by noting that $\sum_{k\neq l}|k-l|^{-1}\geq n\log2-O(1)$. 
\end{proof}

Recall the decompositions (\ref{4.1}) and (\ref{4.2}). Define
$$
S_j(k)=\sum_{h=1}^r\k_{j-h}2^{h-1}  
$$
(recall that we set $\k_{\nu}=0$ for $\nu\leq0$) and note that $0\leq S_j(k)<q$. For $j\geq1$, we introduce the numbers 
\begin{align*}
t_j(k)&=2q(j-1)+q\k_j+S_j(k), \\
a_j(l)&=2q(j-1)+q(1-\l_j)+S_j(l).
\end{align*}
Clearly, 
\begin{equation}\label{4.6}
2q(j-1)\leq t_j(k),a_j(l)<2qj, \quad j=1,\ldots, n.
\end{equation}
Also, it is easy to see that $t_j(k)=a_j(l)$ iff $\k_j\neq \l_j$ and $\k_{\nu}=\l_{\nu}$ for $j-r\leq \nu\leq j-1$. 
Thus, one can rewrite the quantity $A_l(k)$ in terms of $t_j$ and $a_j$:
$$
A_l(k)=\sum_{j=1}^n(1-2\l_j)\1_{t_j(k)=a_j(l)}.
$$ 

Now we are ready to define the points $x_k$ and the numbers $m_l$. Let $B$ be sufficiently large positive integer divisible by $4$ and let
\begin{equation*}
x_k=\frac{2\pi k}{N}+2\pi N^{-2}B^{-1}\sum_{j=1}^nB^{-t_j(k)}, \quad 0\leq k<N.	
\end{equation*}
Then clearly (\ref{2.5}) holds. Let 
\begin{equation}\label{4.7}
m_l=N^2\Big(B^{2qn+1}+0.25B\sum_{j=1}^n(1-2\l_j)B^{a_j(l)}\Big), \quad 0\leq l<N;
\end{equation}
note that these are positive integers due to (\ref{4.6}). By construction,
\begin{equation}\label{4.8}
m_lx_k \equiv \frac{\pi}{2}\Big(A_l(k)+E_l(k)\Big) \pmod{2\pi}, 	
\end{equation}
where
$$
E_l(k)=\sum_{i=1}^n\sum_{j: \, t_j(k)>a_i(l)}(1-2\l_j)B^{a_i(l)-t_j(k)}.
$$

To complete the proof, we introduce the following quantity, whose behavior for most $l$ will be crucial. For $0\leq l<N$, let $r_1(l),\ldots,r_{J(l)}(l)$ be the ``runs of equal digits'' in the sequence $\l_1,\ldots,\l_n$; that is, we define $r_1(l)$ to be the largest integer $r_1$ with 
$$
\l_1=\ldots=\l_{r_1},
$$
then $r_2(l)$ to be the largest integer with $r_2$ with 
$$
\l_{r_1+1}=\ldots=\l_{r_2},
$$
and so on. Then we set 
\begin{equation}\label{4.9}
V(l)=\sum_{\nu=1}^{J(l)}r_{\nu}(l)^2.
\end{equation} 
We claim that, for typical $l$, one has $V(l) \ll n$. Let $l$ be chosen uniformly at random from the integers $0,\ldots,N-1$, and $\P_l$ stand for the corresponding probability. Then the digits $\l_j$ are independent and thus $r_1,\ldots,r_J$ are independent as well. It is more convenient to work instead with the independent random variables $G_1,\ldots G_n$ having distribution $\P(G_i=a)=2^{-a}, a\geq1$. Let $G=\sum_{i=1}^nG_i^2$. Since $J(l)\leq n$, it is easy to see that, for any $y\geq0$, 
\begin{equation}\label{4.10}
\P_l(V(l)\geq y)\leq \P(G\geq y). 	
\end{equation}
Also, 
\begin{align*}
\E G&=n\E G_1^2=n\sum_{a=1}^{\infty}a^22^{-a}=6n, \\
\Var G&=n\Var G_1^2=n\Big(\sum_{a=1}^{\infty}a^42^{-a}-(\E G_1^2)^2\Big)=114n,	
\end{align*}
so that Chebyshev's inequality gives
$$
\P(G\geq 7n)\leq \P\Big(|G-6n|\geq 0.01n^{1/2}(\Var G)^{1/2}\Big) \ll n^{-1}.
$$
It follows from (\ref{4.10})
\begin{equation}\label{4.11}
\#\{l: V(l) \geq 7n\} \ll Nn^{-1}.	
\end{equation}

The final step relies on the following technical lemma. Its proof is similar to the argument used to estimate the right-hand side of (\ref{4.5}) in the previous lemma, but is somewhat more involved.

\begin{lem}\label{lem4.2}
For every $l$, one has	
$$
\sum_{k\neq l}\frac{|E_l(k)|}{|k-l|} \ll B^{-1}(n^2q^{-1}+n+V(l))+n^2B^{-q/4}.	
$$
\end{lem}

\begin{proof} Interchanging the summations, we have
\begin{equation}\label{4.12} 
\sum_{k\neq l}\frac{|E_l(k)|}{|k-l|}\leq \sum_{h\geq1}B^{-h}\sum_{i=1}^n\sum_{\substack{k\neq l\\ j:\, t_j(k)=a_i(l)+h}}\frac{1}{|k-l|}.
\end{equation}
One can trivially estimate the contribution from $h>q/4$ by $O(n^2B^{-q/4})$. Fix $1\leq h\leq q/4$ and $1\leq i\leq n$. If $a_i(l)+h\geq 2qn$, the innermost sum above is empty. Otherwise, there is a unique $j$ such that
$$
2q(j-1)\leq a_i(l)+h<2qj,
$$
and either $j=i$ or $j=i+1$. Write
$$
a_i(l)+h=2q(j-1)+q\beta+s, \qquad \beta\in\{0,1\}, \quad 0\leq s<q.
$$
Thus $t_j(k)=a_i(l)+h$ if and only if 
\begin{equation}\label{4.13}
\kappa_j=\beta, \quad S_j(k)=s.
\end{equation}

First, we show that $l$ itself does not satisfy these two conditions. If $j=i$, this follows from
$$
t_i(l)-a_i(l)=q(2\lambda_i-1)=\pm q.
$$
If $j=i+1$, then 
$$
2qi+q\b+s=a_i(l)+h=2q(i-1)+q(1-\l_i)+S_i(l)+h,
$$
so that necessarily $\lambda_i=\b=0$ and $S_i(l)+h\geq q$. Also, in this case $s=S_i(l)+h-q<h$. Since $S_{i+1}(l)$ is the least nonnegative residue of $2S_i(l)+\lambda_i=2S_i(l)$ modulo $q$, we have
$$
S_{i+1}(l)=q-2h+2s>s.
$$
This proves the claim.

Put $L=2^{n-j}$ and $b=(2s+\beta)L$. For $j\leq r$, we have $S_j(k)<2^{j-1}$. Thus there are no admissible values of $k$ if $s\ge 2^{j-1}$. Otherwise the conditions (\ref{4.13}) determine all the first $j$ digits of $k$, and the admissible values form the single interval 
$$
I_{0,j}=\{b,\ldots,b+L-1\}.
$$
For $j>r$, the two conditions (\ref{4.13}) determine the digits $\kappa_{j-r},\ldots,\kappa_j$ of $k$. Hence the admissible values of \(k\) form the intervals
$$
I_{u,j}=\{2qLu+b,\ldots,2qLu+b+L-1\},
\qquad 0\le u<2^{j-r-1}.
$$
To estimate the contribution of these intervals, write $l=mL+w$, where $0\le w<L$, and put
$$
d_u=2qu+2s+\beta-m.
$$
The interval $I_{u,j}$ then starts at $(m+d_u)L$. Since $l$ is not admissible, $d_u\ne0$. For $|d_u|\ge2$, every $k\in I_{u,j}$ satisfies $|k-l|\ge (|d_u|-1)L$, and hence
$$
\sum_{k\in I_{u,j}}\frac1{|k-l|}\le\frac1{|d_u|-1}.
$$
Since the values of $d_u$ are spaced $2q$ apart, for each $v\geq0$ there are at most two values of \(u\) for which $2qv+2\leq |d_u|\leq 2q(v+1)+1$. Hence, using $|d_u|\leq N$, we obtain
\begin{equation}\label{4.14}
\sum_{u:\,|d_u|\ge2}\ \sum_{k\in I_{u,j}}\frac1{|k-l|}
\leq 2\sum_{v=0}^{N}\frac1{2qv+1}
\ll 1+\frac nq.
\end{equation}
Now we turn to he cases $d_u=1$ and $d_u=-1$. In the former case, the distances $|k-l|$ range from $L-w$ to $2L-w-1$, and in the latter one they range from $w+1$ to $w+L$. Their total contribution is therefore
$$
\ll \log\frac{2L}{\min(w+1,L-w)}.
$$
For $j\leq n-1$, let $\tilde{r}_j(l)$ be the largest integer between $0$ and $n-j-1$ with
$$
\l_{j+1}=\ldots=\l_{j+\tilde{r}_j(l)},
$$
and let $\tilde{r}_n(l)=0$. Since
$$
w=\l_{j+1}2^{n-j-1}+\ldots+\l_n,
$$
it is easy to see that
$$
\min(w+1,L-w)\geq L2^{-\tilde{r}_j(l)-1},
$$
Indeed, if $w=0$ or $w=L-1$, this is immediate since then the right above side is $1/2$. Otherwise, we have  $w\geq L2^{-\tilde{r}_j(l)-1}$ and $L-w\ge L/2$ if $\l_{j+1}=0$, and, if $\l_{j+1}=1$, the same argument applies to $L-1-w$. Therefore,
\begin{equation}\label{4.15}
\sum_{u:\,|d_u|=1}\ \sum_{k\in I_{u,j}}\frac1{|k-l|} \ll \tilde{r}_j(l)+1.	
\end{equation}

Using (\ref{4.14}) and (\ref{4.15}) and putting everything together, we obtain, for each \(i\) and \(h\) under consideration,
$$
\sum_{\substack{k\neq l\\t_j(k)=a_i(l)+h}}\frac1{|k-l|}
\ll 1+\frac nq+\tilde{r}_j(l).
$$
For fixed $h$, each $j$ occurs for at most two values of $i$, since $j\in\{i,i+1\}$. Besides, a run of length $d$ in the binary expansion of $l$ contributes at most $1+\ldots+d\leq d^2$ to $\sum_j\tilde{r}_j(l)$. It follows that 
$$
\sum_j\tilde{r}_j(l)\leq \sum_{\nu=1}^{J(l)}r_{\nu}(l)^2 = V(l).
$$ 
Recalling (\ref{4.12}) an summing first over $i$ and then over $h$, we complete the proof.
\end{proof}

Now we are in a position to finish the proof of Proposition \ref{prop2.2}. By (\ref{4.11}), all but $O(Nn^{-1})$ numbers $l$ enjoy $V(l)\leq 7n$. Fix such $l$ and choose $B$ large enough and $r$ so that $An\leq q=2^r\leq 2An$, where $A>0$ is a large enough constant. Using the inequality $|\sin a-\sin b|\leq |a-b|$, from (\ref{4.8}), Lemmas \ref{lem4.1} and \ref{lem4.2} we deduce that 
\begin{align*} 
\Im\sum_{k\neq l}\frac{e^{im_lx_k}}{k-l} & \geq \sum_{k\neq l}\frac{\sin (A_l(k)\pi/2)}{k-l}-O\big(B^{-1}(n^2q^{-1}+n)+n^2B^{-q/4}\big) \\
& \geq n\log2-O(n^2q^{-1}+n/B+n^2B^{-q/4}) \\
& \geq 0.5n,
\end{align*}
which implies (\ref{2.6}). Finally, by (\ref{4.7}) and our choice of $r$ we have $m_l \leq \exp(O(n^2))$. This concludes the proof of Proposition \ref{prop2.2} and Theorem \ref{th1.1}.


\begin{thebibliography}{99}

\bibitem{AI}
OpenAI, \textit{Almost-everywhere Fourier convergence in $L\log L$}, preprint, 2026.

\bibitem{An}
N.~Yu. Antonov, \textit{Convergence of Fourier series}, East J. Approx. \textbf{2} (1996), no.~2, 187--196.

\bibitem{Bochk}  
S.~V. Bochkarev, \textit{On the problem of the smoothness of functions whose Fourier–Walsh series diverge almost everywhere}, Dokl. Math. 61 (2000), 263--266.

\bibitem{Car}
L. Carleson, \textit{On convergence and growth of partial sums of Fourier series}, Acta Math. \textbf{116} (1966), 135--157.

\bibitem{Chen} 
Y.~M. Chen, \textit{An almost everywhere divergent Fourier series of the class $L(\log^+\log^+L)^{1-\e}$}, J. London Math. Soc. 44 (1969), 643--654.

\bibitem{Hardy} 
G. H. Hardy, \textit{On the summability of Fourier's series}, Proceedings of the London Mathematical Society 2.1 (1913), 365--376.

\bibitem{Hoeffding}
W. Hoeffding, \textit{Probability inequalities for sums of bounded random variables},
J. Amer. Statist. Assoc. \textbf{58} (1963), 13--30.

\bibitem{Hunt}
R.~A. Hunt, \textit{On the convergence of Fourier series},
in: Orthogonal Expansions and their Continuous Analogues,
Southern Illinois Univ. Press, Carbondale, 1968, 235--255.

\bibitem{Kah}
J.-P. Kahane, \textit{Séries de Fourier aléatoires}, Montreal Univ. Press, Montreal, 1967.

\bibitem{Kol1}
A.~N. Kolmogorov, \textit{Une série de Fourier--Lebesgue divergente presque partout}, Fund. Math. \textbf{4} (1923), 324--328.

\bibitem{Kol2}
A.~N. Kolmogorov, \textit{Une série de Fourier--Lebesgue divergente partout}, C. R. Acad. Sci. Paris \textbf{183} (1926), 1327--1329.

\bibitem{Kon}
S.~V. Konyagin, \textit{On everywhere divergence of trigonometric Fourier series}, Sb. Math. \textbf{191} (2000), no.~1, 97--120.

\bibitem{KonCongress2006} 
S. V. Konyagin, \textit{Almost everywhere convergence and divergence of Fourier series}, International Congress of Mathematicians, Vol. II, Eur. Math. Soc., Z\"urich, 2006, 1393--1403.

\bibitem{Kor}
T.~W. Körner, \textit{Everywhere divergent Fourier series}, Colloq. Math. \textbf{45} (1981), 103--118.

\bibitem{Sjolin}
P. Sjölin, \textit{An inequality of Paley and convergence a.e. of Walsh--Fourier series}, Ark. Mat. \textbf{7} (1969), no.~6, 551--570.

\bibitem{Stein} 
E. M. Stein, \textit{On limits on sequences of operators}, Ann. Math., \textbf{74} (1971), 140--170.


\end{thebibliography}
\end{document}